\documentclass[11pt,a4paper]{article}
\usepackage[T1]{fontenc}
\usepackage{amsmath,amssymb,amsthm,amsfonts}
\usepackage{mathtools}
\usepackage{colonequals}
\usepackage{xcolor}
\usepackage{booktabs}
\usepackage{float}
\usepackage[colorlinks=true,linkcolor=black,citecolor=black,urlcolor=blue]{hyperref}
\usepackage{geometry}
\newcommand{\Boxes}{\mathcal{B}}                      

\newtheorem{theorem}{Theorem}[section]
\newtheorem{proposition}[theorem]{Proposition}
\newtheorem{lemma}[theorem]{Lemma}
\newtheorem{corollary}[theorem]{Corollary}

\theoremstyle{definition}
\newtheorem{example}[theorem]{Example}

\DeclareMathOperator{\N}{\mathbb{N}}
\DeclareMathOperator{\Z}{\mathbb{Z}}

\title{\textbf{Gap sets of two-generated numerical semigroups}}

\author{Ranjan~K.~Ram\\[2pt] 
	\small Department of Mathematics, S.~N.~Sinha College, Tekari, Magadh University,\\  
	\small Gaya Ji--824236, Bihar, India\\ 
	\small \texttt{ranjankr@cusb.ac.in} 
	\and 
	Ravi~Ranjan\\[2pt] 
	\small Department of Mathematics, Central University of South Bihar,\\ 
	\small Gaya Ji--824236, Bihar, India\\ 
	\small \texttt{raviranjan23@cusb.ac.in} 
	\and 
	Rishika~Roy\\[2pt] 
	\small Department of Mathematics, Central University of South Bihar,\\ 
	\small Gaya Ji--824236, Bihar, India\\ 
	\small \texttt{royrishika0528@gmail.com}
	\and
	Shubh~N.~Singh\thanks{Corresponding author. ORCID: 0000-0003-4239-0142.}\\[2pt] 
	\small Department of Mathematics, Central University of South Bihar,\\ 
	\small Gaya Ji--824236, Bihar, India\\ 
	\small \texttt{shubh@cub.ac.in} }

\date{}

\begin{document}
	\maketitle
	
\begin{abstract}
\noindent
We provide an explicit description of the gap sets of numerical semigroups of embedding dimension two.

\medskip

\end{abstract}
	
\section{Introduction}
	
Let $\N$ denote the set of nonnegative integers. A \emph{numerical semigroup} is a submonoid $S$ of the monoid $(\N, +)$ such that $\N\setminus S$ is finite. The set $G(S)\colonequals\N\setminus S$ is called the \emph{gap set} of $S$. The elements of $G(S)$ are called the \emph{gaps} of $S$, and the cardinality of $G(S)$ is called the \emph{genus} of $S$. For $S\neq \N$, the largest element of $G(S)$ is called the \emph{Frobenius number} of $S$. 


The study of gap sets and the Frobenius number has played a central role in the theory of numerical semigroups since the inception of the subject. While explicit formulas for the Frobenius number and the genus are well known for numerical semigroups of embedding dimension two (see \cite{syl-ajm82,syl-et84}), the corresponding problems in higher embedding dimensions remain substantially more challenging. Moreover, no direct closed-form description of the gap set is known even in embedding dimension two. 

Moreno-Fr{\'i}as and Rosales \cite{rosales-tjm19} introduced the notion of an \emph{isolated gap} of a numerical semigroup $S$, defined as an element $x\in G(S)$ such that $x-1, x+1 \in S$. Subsequently, Singh and Ram \cite[Theorem~4.8]{shubh-cia25} explicitly determined the isolated gaps of numerical semigroups of embedding dimension two. The present paper complements the work of Singh and Ram \cite{shubh-cia25} by providing an explicit description of the non-isolated gaps of numerical semigroups of embedding dimension two. Combined with the description of isolated gaps obtained in \cite{shubh-cia25}, our results yield a complete description of the gap sets of numerical semigroups of embedding dimension two.


The remainder of this paper is organized as follows. In Section~2, we fix the notation and recall the requisite preliminary notions and foundational results from the theory of numerical semigroups. Section~3 presents the main results of the paper.


\section{Preliminaries and Notation}


For any set $X$, we use $|X|$ to denote the cardinality of $X$. For any sets $A$ and $B$, we define $A\setminus B \colonequals \{x\in A \,\colon x\notin B\}$. Let $\Z$ denote the set of integers. For positive integers $a_1,\ldots,a_k$, let $\gcd(a_1,\ldots,a_k)$ denote their greatest common divisor. Let $a$ and $b$ be coprime positive integers. An integer solution $(x,y)$ of $ax+by=1$ is called a \emph{definitely least solution} if $|x|$ and $|y|$ simultaneously attain their minimum values among all integer solutions of the equation \cite[p.~646]{levit-amm56}. Note that there exists a unique definitely least solution of $ax+by = 1$, and its coordinates have opposite signs.


For integers $m\leq n$, let $[m,n]\colonequals \{k\in \Z \,\colon m \leq k \leq n\}$ and $[m,n)\colonequals \{k\in \Z \,\colon m \leq k < n\}$. By convention, $[m,n]=[m,n)=\varnothing$ whenever $m>n$. Let $A\subseteq \Z$ be a finite subset. Let $\min A$ and $\max A$ denote the minimum and maximum elements of $A$, respectively. Two elements $x,y \in A$ with $x<y$ are called \emph{consecutive} in $A$ if there is no element $z\in A$ such that $x < z<y$. A \emph{box} in $A$ is a maximal subset $B\subseteq A$ such that $|B|\ge 2$ and the elements of $B$ are consecutive in $A$. For subsets $X, Y \subseteq \Z$, let $X-Y \colonequals \{x-y\,\colon x\in X,\ y\in Y\}$. When $X = \{x\}$ for some $x\in \Z$, we abbreviate $\{x\}-Y$ by $x-Y$.

For positive integers $0< a_{1}< \cdots< a_{k}$, let $\langle a_{1}, \ldots, a_{k}\rangle \colonequals \{\lambda_{1} a_{1} + \cdots + \lambda_{k} a_{k}\,\colon \lambda_{i}\in \N\}$. It is well known that $\langle a_{1}, \ldots, a_{k} \rangle$ is a numerical semigroup if and only if $\gcd(a_{1}, \ldots, a_{k}) = 1$ \cite[Lemma~2.1]{rosales-b09}. Moreover, every numerical semigroup can be expressed in this form and admits a unique minimal (under inclusion) finite system of generators \cite[Theorem~2.7]{rosales-b09}.
The \emph{embedding dimension} of a numerical semigroup is the cardinality of its unique minimal system of generators. It is well known that every numerical semigroup of embedding dimension two is symmetric \cite[Corollary~4.7]{rosales-b09}. Let $S$ be a numerical semigroup. The Frobenius number of $S$ is denoted by $F(S)$. The \emph{conductor} of $S$, denoted by $c(S)$, is defined as $c(S)\colonequals F(S)+1$. Let $I(S)$ denote the set of isolated gaps of $S$, and let $N(S)\colonequals \{s\in S\,\colon s< F(S)\}$.


Throughout the rest of the paper, let $a$ and $b$ be coprime positive integers such that $1<a<b$. For terminology, notation, and results not introduced in this paper, we refer the reader to \cite{rosales-b09, tao-b06}. We conclude this section by recalling the following results, which will be needed in the next section.

\begin{lemma}\cite[Lemma]{levit-amm56} \label{le:dls}
A solution $(x, y)$ of the equation $ax+by =1$ is the definitely least solution if and only if both $|x|\leq \frac{b}{2}$ and $|y| \leq \frac{a}{2}$.
\end{lemma}

\begin{lemma}\cite[Lemma~1]{rosales-laa05}\label{le-not-in-s} 
Let $x \in \Z$. Then $x\notin \langle a,b \rangle $ if and only if $x= ab - a\ell -bk$ for some $\ell,k \in \N\setminus \{0\}$.
\end{lemma}


\section{Main Results}
This section is devoted to obtaining an explicit description of the gap sets of numerical semigroups of embedding dimension two. For a numerical semigroup $S$, as in \cite[p.~2341]{shubh-cia25}, we define
\[T(S) \colonequals \big\{s\in N(S)\,\colon s-1, s+1 \notin S\big\}.\]

Recall the following proposition from \cite{shubh-cia25}.

\begin{proposition}\cite[Proposition~3.1]{shubh-cia25}\label{pr:same-card-TS-IS}
If $S$ is a symmetric numerical semigroup, then $|T(S)| = |I(S)|$.
\end{proposition}

The following proposition shows that $T(S) = F(S)-I(S)$ whenever $S$ is a symmetric numerical semigroup.
\begin{proposition}\label{pr:t(s)=f(s)-i(s)}
Let $S$ be a symmetric numerical semigroup. Then $T(S) = F(S)- I(S)$.
\end{proposition}

\begin{proof}[\textbf{Proof}]
Let $s\in T(S)$. Then $s-1, s+1\in G(S)$. Since $S$ is symmetric, it follows that $F(S)-s\in G(S)$ whereas $F(S)-(s-1), F(S)-(s+1)\in S$, and hence $\big(F(S)-s\big)+1, \big(F(S)-s\big)-1\in S$. Therefore $F(S)-s\in I(S)$. Hence $s = F(S)- \big(F(S)-s\big)\in F(S)-I(S)$, which implies that $T(S) \subseteq F(S)- I(S)$. By Proposition~\ref{pr:same-card-TS-IS}, we have $|T(S)|= |I(S)|$. Moreover, $|F(S)-I(S)| = |I(S)|$, and hence $|T(S)|= |F(S)-I(S)|$. Since $T(S) \subseteq F(S)- I(S)$, we conclude that $T(S) = F(S)-I(S)$. 
\end{proof}

In the remainder of this section, we restrict our attention to numerical semigroups $S$ of embedding dimension two. Henceforth, let $S = \langle a, b\rangle$ denote a numerical semigroup of embedding dimension two, let $(u,v)\in \Z^2$ denote the definitely least solution of the equation $ax+by=1$, and let $\psi\colon \N^2\to\N$ denote the map defined by $\psi(x,y)=ax+by$.  Define
\[E^{-}(S)\colonequals\{s\in S\,\colon s-1\notin S,\ s+1\in S\} \quad \text{and} \quad E^{+}(S)\colonequals\{s\in S\,\colon s-1\in S,\ s+1\notin S\}.\]

Furthermore, using the definitely least solution $(u, v)$ of the equation $ax+by = 1$, we define the following sets.
\begin{align*}
	R_{\ell}&\colonequals [0,-u)\times[v,a-v), &
	R_{\ell}'& \colonequals[u,b-u)\times[0,-v), \\
	R_m&\colonequals[-u,b+u)\times[0,v), &
	R_m'&\colonequals[0,u)\times[-v,a+v).
\end{align*}


\begin{lemma} \label{le:E-S} We have
		\begin{equation*}
			E^{-}(S) =
			\begin{cases}
				\psi(R_m), & \text{if $u < 0$},\\
				\psi(R_m'), & \text{if $v< 0$}.
			\end{cases}
		\end{equation*}
\end{lemma}

\begin{proof}[\textbf{Proof}]
Let $s\in E^{-}(S)$. Then $s=ax_{0}+by_{0}$ for some $x_0, y_0\in \N$. Using the fact that $au+bv = 1$, we obtain
	\begin{equation}\label{eq-:s-1}
		s-1 =  a(x_{0}-u)+b(y_{0}-v)
	\end{equation}
	and 
	\begin{equation}\label{eq-:s+1}
		s+1 = a(x_{0}+u)+b(y_{0}+v).
	\end{equation}
	Recall that $u$ and $v$ have opposite signs.  
	
	\vspace{0.5mm}		
	\noindent\textbf{Case~1.} Suppose $u<0$. Then $v>0$. Moreover, $x_0-u > 0$. Since $s\in E^{-}(S)$, we have $s-1 \notin S$. Therefore \eqref{eq-:s-1} forces $y_0 <v$, and hence $y_0 \in [0, v)$. Therefore $y_0+v<2v \leq a$ by  Lemma~\ref{le:dls}. It follows from \eqref{eq-:s+1} and Lemma~\ref{le-not-in-s} that $s+1\in S$ whenever $x_0\ge -u$. Since $s\in E^{-}(S)$, we have $s+1\in S$, and hence $x_0\geq -u$. Introducing $ab-ab$ into \eqref{eq-:s-1}, we obtain $s-1 = ab - a(b+u-x_0) - b(v-y_0)$. As $s-1\notin S$ and $v-y_0 >0$, Lemma~\ref{le-not-in-s} yields $x_0<b+u$, and hence $x_0\in [-u,b+u)$. Hence $s = ax_0 +by_0\in \psi(R_m)$, proving that $E^{-}(S)\subseteq \psi(R_m)$. For the reverse inclusion, let $z\in \psi(R_m)$. Then $z = ax'+by'$ for some $(x', y')\in [-u, b+u) \times [0,v)$. Since $-u \le x' < b+u$ and $0 \le y' < v$, it follows that $z \in S$. Moreover, since $x'+u \geq 0$ and $y'+v > 0$, we have
	$z+1 = a(x'+u) + b(y'+v) \in S$. However, as $b+u-x' > 0$ and $v-y' > 0$, Lemma~\ref{le-not-in-s} implies that $z-1 =ab - a(b+u-x') - b(v-y')\notin S$. Hence $z \in E^{-}(S)$, proving that $\psi(R_m) \subseteq E^{-}(S)$.

	\vspace{0.5mm}
	\noindent\textbf{Case~2.} Suppose $v<0$. Then $u>0$. Moreover, $y_0-v >0$. Since $s\in E^{-}(S)$, we have $s-1 \notin S$. Therefore \eqref{eq-:s-1} forces $x_0 < u$, and hence $x_0\in [0, u)$. Therefore $x_0+u<2u \leq b$ by  Lemma~\ref{le:dls}. It follows from \eqref{eq-:s+1} and Lemma~\ref{le-not-in-s} that $s+1\in S$ whenever $y_0\geq -v$. Since $s\in E^{-}(S)$, we have $s+1\in S$, and hence $y_0\geq -v$. Introducing $ab-ab$ into \eqref{eq-:s-1}, we obtain $s-1=ab-a(u-x_0)-b(a+v-y_0)$. Since $s-1\notin S$ and $u-x_0 >0$, Lemma~\ref{le-not-in-s} yields $y_0<a+v$, and hence $y_0\in [-v, a+v)$. Hence $s =  ax_0+by_0 \in \psi(R_m')$, proving that $E^{-}(S) \subseteq \psi(R_m')$. For the reverse inclusion, let $z\in \psi(R_m')$. Then $z = ax'+by'$ for some $(x', y')\in [0, u) \times [-v, a+v)$. Since $0 \le x' < u$ and $-v \le y' < a+v$, it follows that $z \in S$. Moreover, since $x'+u > 0$ and $y'+v \geq 0$, we have $z+1 = a(x'+u) + b(y'+v) \in S$. However, as $a+v-y'> 0$ and $u-x'>0$, Lemma~\ref{le-not-in-s} implies that $z-1 =  ab -a(u-x') -b (a+v-y')\notin S$. Hence $z \in E^{-}(S)$, proving that $\psi(R_m') \subseteq E^{-}(S)$. 
\end{proof}


As an immediate consequence of Lemma~\ref{le:E-S}, we obtain the following corollary.

\begin{corollary} \label{cor:E-S} We have
	\begin{equation*}
		E^{-}(S) =
		\begin{cases}
			\{ax+by \,\colon (x,y)\in [-u,b+u)\times[0,v) \}, & \text{if $u < 0$},\\
			\{ax+by \, \colon (x,y)\in [0,u)\times[-v,a+v)\}, & \text{if $v< 0$}.
		\end{cases}
	\end{equation*}
\end{corollary}

The following proposition determines the cardinality of $E^{-}(S)$.

\begin{proposition} \label{pr:card-of-E-S}
	We have
	\begin{equation*}
		\vert E^{-}(S)\vert =
		\begin{cases}
			v(b+2u), & \text{if $u < 0$},\\
			u(a+2v), & \text{if $v< 0$}.
		\end{cases}
	\end{equation*}
\end{proposition}

\begin{proof}[\textbf{Proof}]
	\noindent\textbf{Case~1.} Suppose $u<0$. By Lemma~\ref{le:E-S}, we have $E^-(S) = \psi(R_m)$. Noting that $\vert R_m \vert = v(b+2u)$, it suffices to show that the restriction of $\psi$ to $R_m$ is injective. Let $(x, y), (x', y')\in R_m$ with $\psi(x, y) = \psi(x', y')$. Then $ax + by = ax' + by'$, which yields $a(x-x') = b(y'-y)$. Since $\gcd(a,b) = 1$, it follows that $b\mid |x-x'|$ and $a\mid |y-y'|$. Noting that $x, x'\in [-u, b+u)$ and $y, y'\in [0, v)$, Lemma~\ref{le:dls} yields $|x-x'|< b+2u< b$ and $|y-y'|< v< a$. Therefore $|x-x'| = |y-y'|=0$, whence $x = x'$ and $y = y'$, and hence $(x, y) = (x', y')$. Thus, the restriction of $\psi$ to $R_m$ is injective. Hence $|E^-(S)| = \vert\psi(R_m)\vert = \vert R_m \vert = v(b+2u)$.

	\vspace{0.4mm}
	\noindent\textbf{Case~2.} Suppose $v<0$. By Lemma~\ref{le:E-S}, we have $E^-(S) = \psi(R_m')$. Noting that $\vert R_m' \vert = u(a+2u)$, it suffices to show that the restriction of $\psi$ to $R_m'$ is injective. Let $(x, y), (x', y')\in R_{m}'$ with $\psi(x, y) = \psi(x', y')$. Then $ax + by = ax' + by'$, which yields $a(x-x') = b(y'-y)$. Since $\gcd(a,b) = 1$, it follows that $b\mid |x-x'|$ and $a\mid |y-y'|$. Noting that $x, x'\in [0, u)$ and $y, y'\in [-v, a+v)$, Lemma~\ref{le:dls} yields 
	$|x-x'|< u< b$ and $|y-y'|< a+2v< a$. Therefore $|x-x'| = |y-y'|=0$, whence $x = x'$ and $y = y'$, and hence $(x, y) = (x', y')$. Thus, the restriction of $\psi$ to $R_{m}'$ is injective. Hence $\vert E^{-}(S) \vert = |\psi(R_{m}')| = |R_{m}'| = u(a+2u)$. 	
\end{proof}


\begin{proposition} \label{pr:max-E-(S)}
	We have $\max E^{-}(S) =c(S)$.
\end{proposition}

\begin{proof}[\textbf{Proof}]
Since $F(S)\notin S$, whereas $F(S)+k\in S$ for all integers $k\geq 1$, it follows that $c(S)\in E^{-}(S)$. Now let $s\in E^{-}(S)$. Then $s - 1 \notin S$, which implies that $s - 1 \leq F(S)$. Hence $s \leq F(S) + 1 = c(S)$, and therefore $\max E^{-}(S) = c(S)$.
\end{proof}


\begin{lemma}\label{le:E+S} We have
		\begin{equation*}
			E^{+}(S) =
			\begin{cases}
				\psi(R_{\ell})  & \text{if $u < 0$},\\
				\psi(R_{\ell}') & \text{if $v < 0$}.
			\end{cases}
		\end{equation*}
\end{lemma}

\begin{proof}[\textbf{Proof}]
Let $s\in E^{+}(S)$. Then $s=ax_{0}+by_{0}$ for some $x_0, y_0\in \N$. Using the fact that $au+bv = 1$, we obtain
	\begin{equation}\label{eq:s-1}
		s-1 =  a(x_{0}-u)+b(y_{0}-v)
	\end{equation}
	and 
	\begin{equation}\label{eq:s+1}
		s+1 = a(x_{0}+u)+b(y_{0}+v).
	\end{equation}

\noindent Recall that $u$ and $v$ have opposite signs.
	
	\vspace{0.4mm}		
	\noindent\textbf{Case~1.} Suppose $u<0$. Then $v>0$, and hence $y_{0}+v > 0$.
Moreover, $x_0\geq u$ is satisfied for all $x_0\geq 0$. Since $s\in E^{+}(S)$, we have $s+1 \notin S$. Therefore \eqref{eq:s+1} forces $x_0 < -u$, and hence $x_0\in [0, -u)$. Therefore $x_0-u<-2u \leq b$ by  Lemma~\ref{le:dls}. It follows from \eqref{eq:s-1} and Lemma~\ref{le-not-in-s} that $s-1\in S$ whenever $y_0\geq v$. Since $s\in E^{+}(S)$, we have $s-1\in S$, and hence $y_0\geq v$. Introducing $ab-ab$ into \eqref{eq:s+1}, we obtain $s+1=ab+a(x_0+u) -b(a-y_0-v)$. Since $s+1\notin S$ and $-(x_0+u) >0$, Lemma~\ref{le-not-in-s} implies that $y_0<a-v$, and hence $y_0\in [v,a-v)$. Therefore $s = ax_0+by_0\in \psi(R_{\ell})$, proving that $E^+(S)\subseteq \psi(R_{\ell})$. For the reverse inclusion, let $z\in \psi(R_{\ell})$. Then $z= ax'+by'$ for some $(x', y')\in [0,-u)\times[v,a-v)$. Since $0 \le x' < -u$ and $v \le y' < a-v$, it follows that $z \in S$. Moreover, since $x'-u > 0$ and $y'-v \ge 0$, we have
	$z-1 = a(x'-u) + b(y'-v) \in S$. However, as $a-y'-v > 0$ and $(x'+u) < 0$, Lemma~\ref{le-not-in-s} implies that $z+1 = ab + a(x'+u) - b(a-y'-v)\notin S$. Hence $z \in E^{+}(S)$, proving that $\psi(R_{\ell})\subseteq E^{+}(S)$.

	\vspace{0.4mm}
	\noindent\textbf{Case~2.} Suppose $v<0$. Then $u>0$, and hence $x_{0}+u>0$. Moreover, $y_0\geq v$ is satisfied for all $y_0\geq 0$. Since $s\in E^{+}(S)$, we have $s+1 \notin S$. Therefore \eqref{eq:s+1} forces $y_0 < -v$, and hence $y_0\in [0, -v)$. Therefore $y_0-v<-2v \leq a$ by Lemma~\ref{le:dls}. It follows from \eqref{eq:s-1} and Lemma~\ref{le-not-in-s} that $s-1\in S$ whenever $x_0\geq u$. Since $s\in E^{+}(S)$, we have $s-1\in S$, and hence $x_0\geq u$. Introducing $ab-ab$ into \eqref{eq:s+1}, we obtain $s+1=ab-a(b-x_0-u)+b(y_0+v)$. Since $s+1\notin S$ and $-(y_0+v) >0$, Lemma~\ref{le-not-in-s} implies that $x_0<b-u$, and hence $x_0\in [u,b-u)$. Therefore $s =  ax_0+by_0 \in \psi(R_{\ell}')$, proving that $E^{+}(S)\subseteq \psi(R_{\ell}')$. For the reverse inclusion, let $z\in \psi(R_{\ell}')$. Then $z = ax'+by'$ for some $(x', y')\in [u,b-u)\times[0,-v)$. Since $u \le x' < b-u$ and $0 \le y' < -v$, it follows that $z \in S$. Moreover, since $x'-u \ge 0$ and $y'-v > 0$, we have $z-1 = a(x'-u) + b(y'-v) \in S$. However, as $b-x'-u > 0$ and $-(y'+v)>0$, Lemma~\ref{le-not-in-s} implies that $z+1= ab - a(b-x'-u) + b(y'+v) \notin S$. Hence $z \in E^{+}(S)$, proving that $\psi(R_{\ell}')\subseteq E^{+}(S)$. 
\end{proof}

As an immediate consequence of Lemma~\ref{le:E+S}, we obtain the following corollary.

\begin{corollary}\label{cor:E+S} We have
	\begin{equation*}
		E^{+}(S) =
		\begin{cases}
			\{ax+by \,\colon (x,y)\in [0,-u)\times[v,a-v)\}, & \text{if $u < 0$},\\
			\{ax+by \,\colon (x,y)\in [u,b-u)\times[0,-v)\}, & \text{if $v< 0$}.
		\end{cases}
	\end{equation*}
\end{corollary}

The following proposition determines the cardinality of $E^{+}(S)$.

\begin{proposition} \label{pr:card-of-E+S} We have
\begin{equation*}
	\vert E^{+}(S)\vert =
	\begin{cases}
		|u|(a-2v), & \text{if $u < 0$},\\
		|v|(b-2u), & \text{if $v< 0$}.
	\end{cases}
\end{equation*}
\end{proposition}

\begin{proof}[\textbf{Proof}] 
	
\noindent\textbf{Case~1.} Suppose $u<0$. By Lemma~\ref{le:E+S}, we have $E^+(S) = \psi(R_\ell)$. Noting that $|R_{\ell}| = |u|(a-2v)$, it suffices to show that the restriction $\psi$ to $R_{\ell}$ is injective. Let $(x, y), (x', y')\in R_\ell$ with $\psi(x, y) = \psi(x', y')$. Then $ax + by = ax' + by'$, which yields $a(x-x') = b(y'-y)$. Since $\gcd(a,b) = 1$, it follows that $b\mid |x-x'|$ and $a\mid |y-y'|$. Noting that $x, x'\in [0, -u)$ and $y, y'\in [v, a-v)$, Lemma~\ref{le:dls} yields $|x-x'|< |u|< b$ and $|y-y'|< a-2v< a$. Therefore $|x-x'|=|y'-y|=0$, whence $x = x'$ and $y = y'$, and hence $(x, y) = (x', y')$. Thus, the restriction of $\psi$ to $R_\ell$ is injective. Hence $|E^+(S)| = \vert\psi(R_\ell)\vert = \vert R_\ell \vert = |u|(a-2v)$.

  
\vspace{0.4mm}
\noindent\textbf{Case~2.} Suppose $v<0$. By Lemma~\ref{le:E+S}, we have $E^+(S) = \psi(R_{\ell}')$. Noting that $\vert R_{\ell}' \vert = |v|(b-2u)$, it suffices to show that the restriction of $\psi$ to $R_{\ell}'$ is injective. Let $(x, y), (x', y')\in R_{\ell}'$ with $\psi(x, y) = \psi(x', y')$. Then $ax + by = ax' + by'$, which yields $a(x-x') = b(y'-y)$. Since $\gcd(a,b) = 1$, it follows that $b\mid |x-x'|$ and $a\mid |y-y'|$. Noting that $x, x'\in [u, b-u)$ and $y, y'\in [0, -v)$, Lemma~\ref{le:dls} yields $|x-x'|< b-2u< b$ and $|y-y'|< |v|< a$. Therefore $|x-x'| = |y'-y|=0$, whence $x = x'$ and $y = y'$, and hence $(x, y) = (x', y')$. Thus, the restriction of $\psi$ to $R_{\ell}'$ is injective. Hence $\vert E^{+}(S) \vert = |\psi(R_{\ell}')| = |R_{\ell}'| = |v|(b-2u)$. 		    
\end{proof}

Combining Propositions \ref{pr:card-of-E-S} and \ref{pr:card-of-E+S}, we obtain the following corollary.

\begin{corollary} \label{cor:diff-min-max}
We have	$\vert E^{-}(S)\vert =\vert E^{+}(S)\vert+1$.
\end{corollary}

\begin{proof}[\textbf{Proof}]
Recall that $u$ and $v$ have opposite signs.

\vspace{0.4mm}
\noindent\textbf{Case~1.} Suppose $u<0$. Then $\vert E^{-}(S)\vert = v(b+2u)$ by Proposition~\ref{pr:card-of-E-S}, and $\vert E^{+}(S)\vert = -u(a-2v)$ by Proposition~\ref{pr:card-of-E+S}. Hence $\vert E^{-}(S) \vert - \vert E^{+}(S) \vert = v(b + 2u) +u(a - 2v)= au+bv = 1$.

\vspace{0.4mm}
\noindent\textbf{Case~2.} Suppose $v<0$. Then $\vert E^{-}(S)\vert = u(a+2v)$ by Proposition~\ref{pr:card-of-E-S}, and $\vert E^{+}(S)\vert = -v(b-2u)$ by Proposition~\ref{pr:card-of-E+S}. Hence $\vert E^{-}(S) \vert - \vert E^{+}(S) \vert = u(a+2v) +v(b-2u) =  au+bv = 1$.

\vspace{0.4mm}
In either case, we obtain $\vert E^{-}(S) \vert = \vert E^{+}(S) \vert + 1$.
\end{proof}


The next lemma establishes that exactly one element of $E^{+}(S)$ lies strictly between any two consecutive elements of $E^{-}(S)$.

\begin{lemma}\label{le:unique-ele-between-consective}
Let $x, y\in E^{-}(S)$ be consecutive elements with $x < y$. Then there exists a unique element of $E^{+}(S)$ that lies strictly between $x$ and $y$.
\end{lemma}

\begin{proof}[\textbf{Proof}]
Since $x, y \in E^{-}(S)$, we have $x+1\in S$ whereas $y-1 \notin S$. Hence $x < x+1 < y-1 < y$. Set $A = \{z\in G(S)\,\colon x+1 < z < y\}$. Clearly $A\neq \varnothing$, as $y-1\in A$. By the well-ordering principle, $A$ has a smallest element, say $g$. Since $g\in A$, it follows that $x+1 < g < y$, and hence $x < g-1 < y$. By the minimality of $g$, we have $g-1\in S$. We now show that $g-1 \in E^+(S)$.   Since $x \in E^{-}(S)$, we have $x, x+1 \in S$. Since $x+1 < g <y$ and $g-1 \in S$, it follows that $g-1 \geq x+1$, and hence $g-2 \geq x$. By the minimality of $g$, we have $g-2 \in S$. Noting that $(g-1)+1 = g\notin S$, and hence $g-1 \in E^+(S)$. Finally, we prove uniqueness. Let $\vert E^{-}(S) \vert = k$. Then there are $k-1$ distinct pairs of consecutive elements of $E^{-}(S)$. Since $\vert E^{+}(S) \vert = k-1$ by Corollary~\ref{cor:diff-min-max}, it follows that $[x, y]$ contains exactly one element of $E^{+}(S)$.
\end{proof}

By Proposition~\ref{pr:max-E-(S)}, $\max E^{-}(S) =c(S)$, and by Corollary~\ref{cor:diff-min-max}, $\vert E^{-}(S)\vert =\vert E^{+}(S)\vert+1$. Accordingly, letting $\vert E^{+}(S)\vert = k$, we enumerate the elements of $E^{-}(S)$ and $E^{+}(S)$ in increasing order as
\[E^{-}(S) = \{m_1 < m_2< \cdots < m_k < c(S)\} \quad \text{and}\quad E^{+}(S)= \{n_1 < n_2  < \cdots < n_k\}.\] Moreover, by Lemma~\ref{le:unique-ele-between-consective},
 \[m_1 < n_1 < m_2 < n_2 < \cdots < m_k < n_k < c(S).\]
Using this ordering, 
we define the family of intervals in $\N$ as
\[\Boxes(S) \colonequals \{[m_i, n_i] \subseteq \N\,\colon 1\le i \le k\}.\]


\begin{lemma} \label{le:set-B}
Every element of $\Boxes(S)$ is a subset of $N(S)\setminus T(S)$. 
\end{lemma}

\begin{proof}[\textbf{Proof}]
Let $[m_i, n_i]$ be an arbitrary element of $\Boxes(S)$. Note that $n_i+1 \notin S$, as $n_i\in E^{+}(S)$. Therefore $n_i+1 \le F(S)$, and hence $n_i < F(S)$. Suppose, for contradiction, that $[m_i, n_i]\ \nsubseteq N(S)$. Then $m_i < x < n_i$ for some $x \in G(S)$. Note that $m_i +1 \in S$, as $m_i \in E^{-}(S)$.
Set $A = \{g\in G(S)\,\colon m_i+1 < g < n_i\}$. Clearly $A\neq \varnothing$, since $x\in A$. By the well-ordering principle, $A$ has a smallest element, say $g_0$. Since $m_i, m_i+1 \in S$, the minimality of $g_0$ implies that $g_0 - 1, g_0 - 2 \in S$. Recall that $g_0 \notin S$, and hence $g_0 -1 \in E^+(S)$. This contradicts the fact that $[m_i, n_i) \cap E^{+}(S)= \varnothing$. Hence $[m_i,n_i] \subseteq N(S)$. It remains to prove that $[m_i, n_i] \cap T(S) = \varnothing$. Let $x\in [m_i, n_i]$. 

\vspace{0.4mm}
\noindent\textbf{Case~1.} Suppose $x = m_i$. Since $m_i\in E^{-}(S)$, it follows that $x+1 = m_i+1\in S$, and hence $x\notin T(S)$.

\vspace{0.4mm}
\noindent\textbf{Case~2.} Suppose $x = n_i$. Since $n_i\in E^{+}(S)$, it follows that $x-1 = n_i-1\in S$, and hence $x\notin T(S)$.

\vspace{0.4mm}
\noindent\textbf{Case~3.} Suppose $m_i < x < n_i$. Then $m_i\leq x-1< x < x+1\leq n_i$. Since $[m_i, n_i]\subseteq N(S)$, it follows that $x-1, x+1 \in S$, and hence $x\notin T(S)$.

\vspace{0.4mm}
In each case, we obtain $x\notin T(S)$. Hence $[m_i, n_i] \cap T(S) = \varnothing$, and therefore $[m_i, n_i] \subseteq N(S)\setminus T(S)$.
\end{proof}

\begin{proposition} \label{pr:set-N(S)} We have
\[N(S) \setminus T(S)= \bigcup_{i = 1}^{|\Boxes(S)|}[m_i, n_i].\]
\end{proposition}

\begin{proof}[\textbf{Proof}]
Let $|\Boxes(S)| = k$. The inclusion $N(S) \setminus T(S)\subseteq \bigcup_{i = 1}^{k}[m_i, n_i]$ is an immediate consequence of Lemma~\ref{le:set-B}. For the reverse inclusion, let $s\in N(S)\setminus T(S)$. By the definition of $T(S)$,\ since $s\notin T(S)$, it follows that $s-1\in S$ or $s+1\in S$. Let $B$ be the box in $N(S)$ such that $s\in B$, and set $m = \min B$ and $n = \max B$. Clearly $m < n$ and $B= [m, n]$. By the minimality of $m$,  we have $m-1\notin S$ whereas $m+1 \in S$. Hence $m\in E^{-}(S)$. Furthermore, by the maximality of $n$, we have $n+1\notin S$ whereas $n-1\in S$. Hence $n\in E^{+}(S)$. Therefore $B \in \Boxes(S)$, and hence $s\in \bigcup_{i = 1}^{k}[m_i, n_i]$. 
\end{proof}


\begin{theorem} \label{th:gap-set} We have
\[G(S)= \Bigg(\bigcup_{i = 1}^{|\Boxes(S)|} [F(S)-n_i, F(S)-m_i]\Bigg) \cup I(S).\]
\end{theorem}

\begin{proof}[\textbf{Proof}]
Let $|\Boxes(S)| = k$. By Proposition~\ref{pr:set-N(S)}, we have $N(S) \setminus T(S)= \bigcup_{i = 1}^{k}[m_i, n_i]$. Therefore,
\[F(S)- \big(N(S) \setminus T(S)\big) = F(S)- \bigcup_{i = 1}^{k}[m_i, n_i] = \bigcup_{i = 1}^{k}\big(F(S)-[m_i, n_i]\big) = \bigcup_{i = 1}^{k}[F(S)-n_i, F(S)-m_i].\]
Since $S$ is symmetric, Proposition~\ref{pr:t(s)=f(s)-i(s)} implies that $T(S) = F(S)-I(S)$, and hence $F(S)-T(S) = F(S)-\big(F(S)-I(S)\big)= I(S)$. Therefore, since $G(S) = F(S)-N(S)$ and $N(S) = \big(N(S)\setminus T(S)\big)\cup T(S)$, we obtain
\begin{align*}
G(S) &= F(S)- \big(\big(N(S)\setminus T(S)\big)\cup T(S)\big)\\
&= \big(F(S)-\big(N(S)\setminus T(S)\big)\big) \cup \big(F(S)-T(S)\big)\\
&= \Bigg(\bigcup_{i = 1}^{k}[F(S)-n_i, F(S)-m_i]\Bigg) \cup I(S).
\end{align*}
\end{proof}

We conclude the paper with the following examples illustrating Theorem~\ref{th:gap-set}.

\begin{example}
Let $S = \langle 7, 11 \rangle$. Then $F(S) = 7\cdot 11-7-11 = 59$. By Example~4.11 of \cite{shubh-cia25}, $I(S) = \{34, 41, 45, 48, 52, 59\}$, and $(u, v) = (-3, 2)$ is the definitely least solution of the equation $7x+11y = 1$. Since $u<0$, applying Corollaries~\ref{cor:E-S} and~\ref{cor:E+S}, respectively, we obtain  
\begin{align*} 
	E^-(S) &= \{7x+11y\,\colon (x, y)\in [3,8)\times [0,2)\} = \{21,28,32,35,39,42,46,49,53,60\}\\ \shortintertext{and} E^+(S) &= \{7x+11y\,\colon (x, y)\in [0,3)\times [2,5)\} = \{22,29,33,36,40,44,47,51,58\}.
\end{align*} Therefore, $\Boxes(S)=\{[21, 22], [28, 29], [32, 33], [35, 36], [39, 40], [42, 44], [46, 47], [49, 51], [53, 58]\}$. Hence, Theorem~\ref{th:gap-set} and a straightforward computation yield 
\[G(S)=[1, 6]\cup [8, 10] \cup [12, 13] \cup [15, 17] \cup [19, 20]\cup [23, 24]\cup [26, 27]\cup [30, 31]\cup [37, 38] \cup I(S).\]
\end{example}

\begin{example}
Let $S = \langle 7, 16 \rangle$. Then $F(S) = 7\cdot 16 - 7 - 16 = 89$. By Example~3.11 of \cite{shubh-cia25}, 
$I(S) = \{15, 22, 29, 31, 36, 38, 43, 45, 47, 50, 52, 54, 57, 59, 61, 66, 68, 73, 75, 82, 89\}$,
and $(u,v) = (7,-3)$ is the definitely least solution of the equation $7x+16y = 1$. Since $v<0$, applying Corollaries~\ref{cor:E-S} and~\ref{cor:E+S}, respectively, we obtain  
	\begin{align*} 
		E^-(S) &= \{7x+16y\,\colon (x, y)\in [0, 7)\times [3, 4)\} = \{48, 55, 62, 69, 76, 83, 90\}\\ \shortintertext{and} E^+(S) &= \{7x+16y\,\colon (x, y)\in [7, 9)\times [0, 3)\} = \{49, 56, 65, 72, 81, 88\}. 
	\end{align*} Therefore, $\Boxes(S)=\{[48, 49], [55, 56], [62, 65], [69, 72], [76, 81], [83, 88]\}$. Hence, Theorem~\ref{th:gap-set} and a straightforward computation yield
	
	\[G(S) = [1, 6]\cup [8, 13]\cup [17, 20]\cup [24, 27]\cup [33, 34]\cup [40, 41] \cup I(S).\]
\end{example}



\begin{thebibliography}{10}
	

	
	\bibitem{levit-amm56}
	R.~J.~Levit,
	\newblock{A minimum solution of a {D}iophantine equation},
	\newblock{\em Amer.~Math.~Monthly}, 63(9), 646--651, 1956.
	
\bibitem{rosales-tjm19}
M.~A.~Moreno-Fr{\'i}as and J.~C.~Rosales,
\newblock{Perfect numerical semigroups},
\newblock{\em Turkish~J.~Math.}, 43(3), 1742--1754, 2019.
	
	
\bibitem{rosales-laa05}
J.~C.~Rosales,
\newblock{Fundamental gaps of numerical semigroups generated by two elements},
\newblock{\em Linear Algebra Appl.}, 405, 200--208, 2005.
	

\bibitem{rosales-b09}
J.~C.~Rosales and P.~A.~Garc{\'\i}a-S{\'a}nchez.
\newblock{\emph{Numerical Semigroups}}.
\newblock{Vol.~20, Springer, 2009}.
	
\bibitem{shubh-cia25}
S.~N.~Singh and R.~K.~Ram,
\newblock{On isolated gaps of numerical semigroups of embedding dimension two},
\newblock{\emph{Comm.~Algebra}}, 53(6), 2340--2347, 2025.


\bibitem{syl-ajm82}
J.~J.~Sylvester,
\newblock{On subvariants, i.e. semi-invariants to binary quantics of an unlimited order},
\newblock{\emph{Amer.~J.~Math.}}, 5(1), 79--136, 1882.


\bibitem{syl-et84}
J.~J.~Sylvester,
\newblock{Mathematical questions with their solutions},
\newblock{\emph{Educational Times}}, 41, 21, 1884.


\bibitem{tao-b06}
T.~Tao and V.~H.~Vu,
\newblock{\emph{Additive Combinatorics}},
\newblock{Cambridge Studies in Advanced Mathematics, Vol.~105},
\newblock{Cambridge University Press, Cambridge, 2006}.


\end{thebibliography}
\end{document}